\documentclass[11pt, twoside, a4paper]{article}

\usepackage{amsmath}     				
\usepackage{amssymb}   					
\usepackage{amsthm}     				
\usepackage{graphicx}    				

\usepackage{textcomp}    				
\usepackage[T1]{fontenc} 				
\usepackage{marvosym}    				
\usepackage[sc]{mathpazo}  	 			

\usepackage{authblk} 					
\usepackage{xcolor}  					
\usepackage{lastpage} 					

\usepackage{orcidlink}                 

\usepackage{enumitem}
\usepackage{multirow}	 				
\usepackage[noadjust]{cite}			

\usepackage[width=136mm]{caption}		

\usepackage{hyperref} 					

\definecolor{ForestGreen}{rgb}{0.15,0.416,0.18}
\definecolor{EgyptBlue}{rgb}{0.063,0.2,0.65}
\hypersetup{
	pdftitle={Positive periodic solutions of the fractional Lotka-Volterra system},
	pdfauthor={Dimiter Petkov Tsvetkov},
	colorlinks=true,
	linkcolor=EgyptBlue,         
   citecolor=EgyptBlue,          
   urlcolor=ForestGreen          
}

\newtheorem{theorem}{Theorem}[section]

\newtheorem{lemma}[theorem]{Lemma}
\newtheorem{proposition}[theorem]{Proposition}

\theoremstyle{definition}

\theoremstyle{definition}

\theoremstyle{definition}

\numberwithin{equation}{section}
\numberwithin{table}{section}
\numberwithin{figure}{section}

\title{Positive periodic solutions of the fractional Lotka--Volterra system}

\author{\orcidlink{0000-0002-0404-5906}\,\textbf{Dimiter Petkov Tsvetkov}\footnote{Email: \href{mailto:dimiter.p.tsvetkov@gmail.com}{dimiter.p.tsvetkov@gmail.com}}}
\affil{Department of Communication and Information Systems, ``Vasil Levski'' National Military University, Veliko Tarnovo, Bulgaria}

\newcommand\shorttitle{Positive periodic solutions of the fractional Lotka--Volterra system}
\newcommand\authorsshort{D. P. Tsvetkov}

\newcommand{\doi}[1]{\url{https://doi.org/#1}}

\makeatletter
\renewcommand{\maketitle}{\bgroup\setlength{\parindent}{0pt}

\begin{picture}(20,20)
     \put(-50,-5){\includegraphics[width=2.9truecm]{\ejqtdelogo}}
  \end{picture}

\vspace{1truecm}
\begin{center}{\vbox{\titlefont\@title}}\end{center}
\vspace{0.5truecm}
\begin{center}{\@author} \end{center}

\egroup
}

\renewcommand{\@fnsymbol}[1]{%
    \ifcase#1 \or {\,\Letter\!} \or\textasteriskcentered\or \textasteriskcentered\textasteriskcentered 
    \else\@ctrerr\fi}
\makeatother

\newcommand*{\titlefont}{\fontsize{18}{21.6}\selectfont\textbf}

\makeatletter
\renewcommand\@author{\ifx\AB@affillist\AB@empty\AB@author\else
      \ifnum\value{affil}>\value{Maxaffil}\def\rlap##1{##1}%
    \AB@authlist\\[\affilsep]\vbox{\AB@affillist}
    \else  \AB@authors\fi\fi}
\makeatother

\makeatletter
\def\Year{20XX}
\def\IssueNumber{XX}
\def\ps@plain{
\def\@oddhead{\ifnum\thepage=1\hss\baselineskip8pt
\vtop to 0 pt{\vskip-0.4truecm\noindent\hbox to\hsize{\hspace{1.3truecm}\Large
Electronic Journal of Qualitative Theory of Differential Equations\hss}%
\vskip 0.1truecm
\noindent\hbox{\hspace{1.3truecm}\footnotesize \Year, No.\ {\bf \IssueNumber}, {1--\begin{NoHyper}\pageref{LastPage}\end{NoHyper}};\enspace \href{https://doi.org/10.14232/ejqtde.\Year.1.\IssueNumber}{https:/\!/doi.org/10.14232/ejqtde.\Year.1.\IssueNumber}} \hfill \hbox{\footnotesize \href{https://www.math.u-szeged.hu/ejqtde/}{www.math.u-szeged.hu/ejqtde/}}
\vss}
\else
\hss\textit{\shorttitle}\hss\hbox to 0pt{\hss\thepage}\fi}\def\@oddfoot{}
\def\@evenhead{\hbox to 0pt{\thepage\hss} \hss\textit{\authorsshort}\hss}
\def\@evenfoot{}
}
\makeatother

\makeatletter
\renewcommand{\maketitle}{\bgroup\setlength{\parindent}{0pt}
\vspace*{0.3truecm}
\begin{center}{\vbox{\titlefont\@title}}\end{center}
\vspace{0.5truecm}
\begin{center}{\@author} \end{center}
\egroup}
\def\ps@plain{%
\def\@oddhead{\ifnum\thepage=1\hfil\else\hss\textit{\shorttitle}\hss\hbox to 0pt{\hss\thepage}\fi}%
\def\@oddfoot{\ifnum\thepage=1\hfil\thepage\hfil\fi}%
\def\@evenhead{\hbox to 0pt{\thepage\hss}\hss\textit{\authorsshort}\hss}%
\def\@evenfoot{}}
\makeatother

\begin{document}

\maketitle

\pagestyle{plain}

\begin{center}
\noindent
\begin{minipage}{0.85\textwidth}\parindent=15.5pt

\medskip

{\small{
\noindent {\bf Abstract.} We consider the periodic predator--prey system studied by the author in 1996 (Serdica Math.\ J.\ 22), with the derivative replaced by a fractional one of order $\alpha\in(0,1]$. Equations with the Caputo derivative with a fixed lower limit have no nonconstant periodic solutions, so we use two natural settings: the Caputo derivative with the memory reset at the start of each period, and the Weyl derivative. We prove a two-sided Harnack estimate for positive periodic solutions of linear fractional equations with a periodic coefficient. This yields a priori bounds and the existence of a positive periodic solution for every $\alpha\in(0,1]$ in both settings, provided the interaction coefficients are strictly positive. Without this extra condition we prove existence for $\alpha$ close to 1 in the first setting. Numerical computations for $\alpha$ between 0.1 and 1 illustrate the results.}
\smallskip

\noindent {\bf{Keywords:}} fractional derivatives, Caputo derivative, Weyl derivative, Lotka--Volterra system, periodic solutions, Harnack inequality.
\smallskip

\noindent{\bf{2020 Mathematics Subject Classification:}} 34A08, 26A33, 34C25, 92D25, 47H11.
}

\end{minipage}
\end{center}

\section{Introduction}

This paper continues the author’s earlier work on positive periodic solutions of population and biochemical models in a periodic environment \cite{T96,TG97,GT01,TA20}. In \cite{T96}, the classical periodic Lotka–Volterra predator–prey system was studied by means of Krasnosel’skii’s theory of the index of fixed points in cones, under the sole (and in fact minimal) assumption that the coefficients are nonnegative, periodic and not identically zero. A similar approach was applied in \cite{TA20}.

Here we consider the problem of \cite{T96} with derivatives of order \(\alpha\in(0,1]\), the case \(\alpha=1\) being the classical one. We start from the classical system
\[ x'=(\varepsilon_1(t)-\gamma_1(t)y)x,\qquad y'=(-\varepsilon_2(t)+\gamma_2(t)x)y, \]
where \(x\) and \(y\) denote the prey and predator densities and \(\varepsilon_i,\gamma_i\) are continuous \(\omega\)-periodic functions. The question is whether the derivative can be replaced by a fractional derivative of order \(\alpha\) so that a positive \(\omega\)-periodic solution still exists under conditions as weak as in \cite{T96}. For the usual fractional derivatives, however, the question is vacuous, since nonconstant periodic solutions do not exist (see below). We therefore work in two settings in which periodicity is meaningful, the Caputo derivative with the memory reset at the beginning of each period (model C) and the Weyl derivative (model W), and prove existence in both (Theorems~\ref{thm:1}–\ref{thm:3}).

The study of predator–prey systems in a periodic environment goes back at least to Cushing \cite{Cus77}, who obtained positive periodic solutions by global bifurcation from the semitrivial solution, under logistic self-limitation of the prey. The subject has since grown into an extensive literature. For predator–prey systems see, for instance, \cite{AO94,Li99,LPP20,TA20}; for competing species, \cite{Gop85,AL86,Zan92,AhL95,Ti95,BZ98,GT01} and the references therein. The main tool in these works is topological degree: the cone index and the compression–expansion theorems of Krasnosel’skii \cite{KZ84,GS77} in \cite{T96,TA20,LPP20}, and Mawhin’s coincidence degree \cite{GM77}, applied to periodic predator–prey systems with delays in \cite{Li99}. A short proof of the result of \cite{T96} by Mawhin’s continuation theorem is given in the Appendix; it is the starting point of the present paper.

A fractional derivative weights the past rates of change by a power law; that is, it models memory without a characteristic time scale; this is well established in viscoelasticity \cite{BT83,Mai10} and anomalous diffusion \cite{MK00}, while in population dynamics the order \(\alpha\) is introduced phenomenologically. In model C the memory lasts one period, as in seasonal populations; in model W it is infinite, and the periodic solution describes an established regime. The subject of the present paper is the qualitative theory of the resulting system, considered in dimensionless form: the existence of positive periodic solutions and a priori bounds for them.

Fractional predator–prey models have been studied extensively, mostly with respect to equilibria, their stability and numerical simulation (see, e.g., \cite{AES07} and the references therein). The situation is different for periodic solutions. A fractional derivative with a fixed lower limit of a nonconstant periodic function is not periodic with the same period, and therefore fractional systems with constant or periodic coefficients have no nonconstant periodic solutions of class \(C^1\). Tavazoei and Haeri \cite{TH09} stated this for autonomous Caputo systems (see also \cite{Tav10}). Kaslik and Sivasundaram \cite{KS12} gave a proof based on the Mellin transform, which covers the Caputo, Riemann–Liouville and Grünwald–Letnikov derivatives and the nonautonomous periodic case; they also pointed out a gap in the argument of \cite{TH09,Tav10}, while confirming the statements. In the same paper they construct impulses that restore periodicity and mention Weyl derivatives, which preserve periodicity. A related approach uses piecewise Caputo derivatives with the memory reset at the beginning of each period, studied for periodic impulsive equations by Fečkan and Wang \cite{FW19} and, by contraction arguments for semilinear systems, by Zhang and Xiong \cite{ZX20}. The corresponding periodic boundary value problem and its Green function were analyzed by Zuo and Wang \cite{ZW22}; for periodic boundary value problems of fractional order see also \cite{BNR09}. Model C of the present paper follows this related approach, and model W uses the Weyl derivative. To the best of our knowledge, there are no results on positive periodic solutions of the fractional Lotka–Volterra system in either setting.

The main tool of the paper is a two-sided Harnack estimate for positive periodic solutions of the scalar linear equation \(D^\alpha z=c(t)z\). Harnack-type estimates for time-fractional equations are due to Zacher: a weak Harnack inequality for \(\partial_t^\alpha(u-u_0)+\sigma u=0\), \(\sigma\ge0\), with the optimal exponent \(1/(1-\alpha)\) \cite{Zac07}, the full Harnack inequality for the Riemann–Liouville operator \cite{Zac11}, and a weak Harnack inequality for time-fractional diffusion equations in divergence form \cite{Zac13}. These results concern initial value problems and do not apply directly to periodic solutions with a coefficient \(c(t)\) of variable sign; our estimates use periodicity in an essential way. We share with \cite{VZ08,Zac13} the key inequality for convex functions (Lemma~\ref{lem:4}), and with \cite{Zac13} the logarithmic substitution.

Section 2 describes the two settings, Section 3 states the results, Sections 4–5 contain the auxiliary results and the Harnack estimates, Section 6 the a priori bounds and the proofs, Section 7 the numerical results, and Section 8 some remarks, including an open problem. The Appendix treats the classical case \(\alpha=1\).

\section{Setting}

Let \(\varepsilon_1,\varepsilon_2,\gamma_1,\gamma_2\) be continuous \(\omega\)-periodic functions. We generalize the classical system \cite{T96}
\[ x'=(\varepsilon_1(t)-\gamma_1(t)y)x,\qquad y'=(-\varepsilon_2(t)+\gamma_2(t)x)y \]
in two ways.

\textbf{Model C (Caputo with reset).} On each interval \((k\omega,(k+1)\omega]\) we solve
\[ {}^{C}\!D^{\alpha}_{k\omega}x=(\varepsilon_1-\gamma_1y)x,\qquad {}^{C}\!D^{\alpha}_{k\omega}y=(-\varepsilon_2+\gamma_2x)y, \]
where \[{}^{C}\!D^{\alpha}_{a}v=\frac{d}{dt}I^{1-\alpha}_a\big(v-v(a)\big)\] is the regularized Caputo derivative \cite{Die10,KST06} (for absolutely continuous \(v\) it coincides with the classical Caputo derivative), and the solution is continuous at the points \(k\omega\). Equivalently, on each period \[x=x(k\omega)+I^\alpha_{k\omega}[(\varepsilon_1-\gamma_1y)x],\] and similarly for \(y\). Such a function is \(\omega\)-periodic if and only if its restriction to \([0,\omega]\) solves the Cauchy problem with lower limit 0 and \(x(\omega)=x(0)\), \(y(\omega)=y(0)\) \cite{FW19,ZX20}. We therefore work on \([0,\omega]\) with \(D^\alpha={}^{C}\!D^\alpha_0\); \(I^\alpha\) is the Riemann–Liouville integral, and \(w(s)=(\omega-s)^{\alpha-1}\) is the weight in \(I^\alpha v(\omega)=\frac1{\Gamma(\alpha)}\int_0^\omega w\,v\,ds\).

\textbf{Model W (Weyl).} We seek \(\omega\)-periodic \(x,y\) with
\[ D^{\alpha}_{W}x=(\varepsilon_1-\gamma_1y)x,\qquad D^{\alpha}_{W}y=(-\varepsilon_2+\gamma_2x)y, \]
\[ D^{\alpha}_{W}v(t)=\frac{\alpha}{\Gamma(1-\alpha)}\int_0^\infty\frac{v(t)-v(t-\tau)}{\tau^{1+\alpha}}\,d\tau. \]
On periodic functions \(D^\alpha_W\) acts as the Fourier multiplier \((ik\nu)^\alpha=|k\nu|^\alpha e^{i\alpha\pi\operatorname{sgn}(k)/2}\), \(\nu=2\pi/\omega\) (for \(\alpha=1\), \(D^1_W=d/dt\)). It therefore preserves periodicity, and the mean of \(D^\alpha_W v\) is zero. We take \(D^\alpha_W\) in this Fourier (distributional) sense; for \(v\in C^{\theta}_\omega\) with \(\theta>\alpha\) the integral above converges absolutely and gives the same function (\cite[Lemma 19.2]{SKM93}, after unfolding the periodic kernel). In model W we set \(w\equiv1\).

At \(\alpha=1\) both models coincide with the classical system. Throughout, \(\bar f=\max f\), \(\underline f=\min f\), \[\langle v\rangle=\frac1\omega\int_0^\omega v\,dt,\] and ``solution'' means a positive \(\omega\)-periodic solution. We denote by \(C_\omega\) the space of continuous \(\omega\)-periodic functions with the maximum norm, and by \(C^\theta_\omega\), \(\theta\in(0,1)\), its subspace of functions that are Hölder continuous with exponent \(\theta\); \(C^\theta[0,\omega]\) is defined similarly.

\textbf{Hypotheses.} (H) is the hypothesis of \cite{T96}: \(\varepsilon_i,\gamma_i\ge0\) and \(\varepsilon_i,\gamma_i\not\equiv0\). (H\(^+\)) is (H) together with \(\underline{\gamma_1},\underline{\gamma_2}>0\). In Sections 4 and 5 and in Proposition~\ref{prop:8} the coefficients are assumed, in addition, to be Hölder continuous: \(\varepsilon_i,\gamma_i\in C^{\theta_0}\) for some \(\theta_0\in(0,1)\). This technical assumption ensures the regularity of solutions (Lemma~\ref{lem:3}) needed to apply the inequality for convex functions (Lemma~\ref{lem:4}) pointwise; it is removed at the end of Section 6.

\section{Results}

\begin{theorem}[{model C}]\label{thm:1}

Under (H\(^+\)), for every \(\alpha\in(0,1]\), model C has a positive \(\omega\)-periodic solution.
\end{theorem}

\begin{theorem}[{model W}]\label{thm:2}

Under (H\(^+\)), for every \(\alpha\in(0,1]\), model W has a positive \(\omega\)-periodic solution.
\end{theorem}

\begin{theorem}[{near \(\alpha=1\)}]\label{thm:3}

Under (H) there is \(\alpha_0<1\), depending on the coefficients, such that model C has a positive \(\omega\)-periodic solution for \(\alpha\in(\alpha_0,1]\).
\end{theorem}

The proofs are based on a two-sided Harnack estimate (Lemmas~\ref{lem:6} and~\ref{lem:7}). In the fractional case the one-sided bound \(x'/x\le\varepsilon_1\), which controls the oscillation of \(\ln x\) in the classical proof, is not sufficient. The reason is the memory effect: after a sharp decrease, \(x\) can recover while \(D^\alpha x\) stays negative. Therefore the upper and lower estimates are obtained in different ways: the upper one follows from the positivity and integrability of the Green function, and the lower one from an inequality for convex functions applied to \(\ln x\).

\section{Auxiliary results}

\begin{lemma}[{Green function, model C; \cite[Theorem 3.1]{ZW22}}]\label{lem:1}

For \(\mu>0\) the problem \(D^\alpha x+\mu x=f\), \(x(0)=x(\omega)\) with continuous \(f\) has the unique solution \(x(t)=\int_0^\omega G_\mu(t,s)f(s)\,ds\), where, with the Mittag-Leffler functions \[E_{\alpha,\beta}(z)=\sum_{j\ge0}\frac{z^j}{\Gamma(\alpha j+\beta)},\qquad E_\alpha=E_{\alpha,1},\]
\[ \begin{aligned} G_\mu(t,s)&=(t-s)^{\alpha-1}E_{\alpha,\alpha}\!\big(-\mu(t-s)^\alpha\big)\mathbf 1_{s<t}\\ &\quad+\frac{E_\alpha(-\mu t^\alpha)\,(\omega-s)^{\alpha-1}E_{\alpha,\alpha}\!\big(-\mu(\omega-s)^\alpha\big)}{1-E_\alpha(-\mu\omega^\alpha)}.  \end{aligned} \]
Moreover, \(G_\mu>0\), \(\int_0^\omega G_\mu(t,s)\,ds=1/\mu\), and \(S_q:=\sup_t\|G_\mu(t,\cdot)\|_{L^q}<\infty\) for every \(q\in[1,1/(1-\alpha))\) (every \(q\in[1,\infty]\) when \(\alpha=1\)). For \(\alpha\in[\alpha_*,1]\) and a fixed \(q\in[1,1/(1-\alpha_*))\), \(S_q\) is bounded uniformly in \(\alpha\).
\end{lemma}

\begin{proof}

The solution of the Cauchy problem is \[x(t)=x(0)E_\alpha(-\mu t^\alpha)+\int_0^t(t-s)^{\alpha-1}E_{\alpha,\alpha}(-\mu(t-s)^\alpha)f(s)\,ds.\] The condition \(x(\omega)=x(0)\) determines \(x(0)\). The functions \(E_\alpha(-z)\) and \(E_{\alpha,\alpha}(-z)\) are positive for \(z\ge0\) (\(E_\alpha(-z)\) is completely monotone \cite{Pol48}, \cite{GKMR20}, and \(E_{\alpha,\alpha}(-z)=-\alpha\frac{d}{dz}E_\alpha(-z)\)), and \(E_\alpha(-\mu\omega^\alpha)<1\); hence \(G_\mu>0\). The function \(x\equiv1\) solves the problem with \(f\equiv\mu\), which gives \(\int_0^\omega G_\mu\,ds=1/\mu\). Both singularities \((t-s)^{\alpha-1}\) and \((\omega-s)^{\alpha-1}\) lie in \(L^q\) when \(q(1-\alpha)<1\). Positivity and the value of the integral can also be found in \cite[Lemma 3.3, Proposition 3.4]{ZW22}. For the uniform bound we use \(0<E_{\alpha,\alpha}(-z)\le1/\Gamma(\alpha)\) and \(0<E_\alpha(-z)\le1\) for \(z\ge0\); moreover, \(1-E_\alpha(-\mu\omega^\alpha)\) is continuous in \(\alpha\) and positive on \([\alpha_*,1]\), hence \(\ge\delta>0\) with \(\delta\) depending on \(\mu,\omega,\alpha_*\). Therefore
\[ S_q\le\frac{1+1/\delta}{\Gamma(\alpha)}\Big(\int_0^\omega \tau^{q(\alpha-1)}\,d\tau\Big)^{1/q}=\frac{1+1/\delta}{\Gamma(\alpha)}\Big(\frac{\omega^{1-q(1-\alpha)}}{1-q(1-\alpha)}\Big)^{1/q}, \]
which is bounded uniformly for \(\alpha\in[\alpha_*,1]\).
\end{proof}

\begin{lemma}[{Green function, model W}]\label{lem:2}

For a continuous \(\omega\)-periodic \(f\) with \(\langle f\rangle=0\), the unique periodic solution of \(D^\alpha_W v=f\) (in the Fourier sense) with \(\langle v\rangle=0\) is the periodic convolution \(v=G_0*f\), \((G_0*f)(t)=\int_0^\omega G_0(t-s)f(s)\,ds\) with \(G_0\) extended periodically, where
\[ G_0(t)=\frac{\omega^{\alpha-1}}{\Gamma(\alpha)}\,\zeta\!\Big(1-\alpha,\frac t\omega\Big),\qquad 0<t\le\omega, \]
and \(\zeta(s,a)\) is the Hurwitz zeta function. Moreover, \(G_0^+\in L^q\) for \(q<1/(1-\alpha)\), and, for \(\alpha<1\), \[\min G_0=G_0(\omega)=\omega^{\alpha-1}\zeta(1-\alpha)/\Gamma(\alpha)<0\] (for \(\alpha=1\) the minimum is \(-1/2\), in agreement with \(\zeta(0)=-1/2\)).
\end{lemma}

\begin{proof}

The Fourier coefficients of \(G_0\) are \(\frac1\omega(ik\nu)^{-\alpha}\) for \(k\ne0\) and zero for \(k=0\). With \(\nu=2\pi/\omega\) we have \(G_0(t)=\omega^{-1}\nu^{-\alpha}\Psi^\alpha_+(\nu t)\), where \(\Psi^\alpha_+\) is the \(2\pi\)-periodic Weyl kernel of \cite[\S 19]{SKM93}, and formula (19.9) there gives \(\Gamma(\alpha)\Psi^\alpha_+(\tau)=(2\pi)^\alpha\zeta(1-\alpha,\tau/2\pi)\) for \(0<\tau<2\pi\). The minimum follows from \(\partial_a\zeta(s,a)=-s\,\zeta(s+1,a)<0\) and \(\zeta(s)<0\) for \(0<s<1\). As \(\alpha\to1\) one obtains \[G_0(t)=\frac12-\frac t\omega. \qedhere \]
\end{proof}

\begin{lemma}[{regularity}]\label{lem:3}

Let \(\alpha\in(0,1)\), let \(\varepsilon_i,\gamma_i\ge0\) belong to \(C^{\theta_0}\), and let \(\eta=\min(\theta_0,\alpha)\), decreased if necessary so that \(\alpha+\eta<1\). (For \(\alpha=1\) the corresponding statements are classical.)

\begin{enumerate}[label=(\alph*)]

\item In model C every solution satisfies \(x,y\in C^\alpha[0,\omega]\) and \[x-x(0)-F(0)t^\alpha/\Gamma(1+\alpha)\in C^{\alpha+\eta}[0,\omega],\] where \(F=(\varepsilon_1-\gamma_1y)x\); the same holds for \(y\). For \(v\in\{x,y,\ln x,\ln y\}\) the Marchaud form
\[ D^\alpha v(t)=\frac{1}{\Gamma(1-\alpha)}\Big[\frac{v(t)-v(0)}{t^\alpha}+\alpha\int_0^t\frac{v(t)-v(s)}{(t-s)^{1+\alpha}}\,ds\Big] \]
converges for every \(t\in(0,\omega]\), is continuous on \((0,\omega]\) and bounded, and \(v-v(0)=I^\alpha D^\alpha v\).

\item In model W every positive solution \(z=(x,y)\) of \(Lz=\lambda Nz\) (Section 6) lies in \(C^{\alpha+\eta}_\omega\), together with its logarithm. Hence the Marchaud integral converges absolutely and equals the Fourier derivative \cite[Lemma 19.2]{SKM93}.
\end{enumerate}
\end{lemma}

\begin{proof}

(a) \(F\) is bounded, so \(x-x(0)=I^\alpha F\in C^\alpha\) \cite[\S 3]{SKM93}, and likewise for \(y\). Then \(F\in C^\eta\), and by \cite[Theorem 3.1]{SKM93} \[x-x(0)=F(0)t^\alpha/\Gamma(1+\alpha)+\tilde x,\qquad \tilde x\in C^{\alpha+\eta}[0,\omega].\] Let \(v\in\{x,y,\ln x,\ln y\}\). Since \[\ln x(t)-\ln x(s)=\frac{x(t)-x(s)}{x(t)}+O(|x(t)-x(s)|^2)\] (recall \(\min x>0\)) and \(2\alpha\ge\alpha+\eta\), in all four cases \[|v(t)-v(s)|\le C\big(t^\alpha-s^\alpha\big)+C(t-s)^{\alpha+\eta},\qquad 0\le s<t\le\omega.\] Consider the truncated integrals \[\psi_\epsilon(t)=\int_0^{t-\epsilon}\frac{v(t)-v(s)}{(t-s)^{1+\alpha}}\,ds\quad(t>\epsilon),\qquad \psi_\epsilon(t)=0\quad(t\le\epsilon).\] They are bounded uniformly in \(\epsilon\) and \(t\), because \[\int_0^t\frac{t^\alpha-s^\alpha}{(t-s)^{1+\alpha}}\,ds=\int_0^1\frac{1-\sigma^\alpha}{(1-\sigma)^{1+\alpha}}\,d\sigma<\infty,\qquad \int_0^t(t-s)^{\eta-1}\,ds\le\omega^\eta/\eta,\] and they converge, at every \(t\in(0,\omega]\), to the integral in the Marchaud form. The convergence is uniform on \([t_0,\omega]\) for every \(t_0>0\): if \(t\ge t_0\) and \(t-s\le t_0/2\), then \(t^\alpha-s^\alpha\le\alpha(t_0/2)^{\alpha-1}(t-s)\), so the part of the integral over \((t-\epsilon,t)\) is \(O(\epsilon^{1-\alpha}+\epsilon^\eta)\). Moreover, \((v(t)-v(0))/t^\alpha\) is bounded. Hence the Marchaud form \(g\) of \(v\) is defined at every \(t\in(0,\omega]\), is bounded and continuous there, and \(\psi_\epsilon\) converges in \(L^p(0,\omega)\) for every \(p<\infty\). By \cite[Theorem 13.2]{SKM93}, applied to \(v-v(0)\), this gives \(v-v(0)=I^\alpha g\). (The truncation used in that theorem differs from \(\psi_\epsilon\) only on \([0,\epsilon]\), by a function bounded independently of \(\epsilon\), because \(|v(t)-v(0)|\le Ct^\alpha\); this does not change the limit in \(L^p\).) Then \(I^{1-\alpha}(v-v(0))=I^1g\), and since \(g\) is continuous on \((0,\omega]\), \(D^\alpha v=\frac{d}{dt}I^{1-\alpha}(v-v(0))=g\) at every \(t\in(0,\omega]\). For \(v=x\) we also have \(x-x(0)=I^\alpha F\), so \(I^\alpha(g-F)=0\) and \(g=F\) on \((0,\omega]\); similarly for \(y\).

(b) We have \(x-\langle x\rangle=G_0*f\), where \(f\in C_\omega\) is the first component of \(\lambda N(z)\) and \(\langle f\rangle=0\). Periodic fractional integration maps continuous functions into \(C^\alpha_\omega\) and mean-zero functions of \(C^\eta_\omega\) into \(C^{\alpha+\eta}_\omega\) \cite[Theorem 19.4]{SKM93}. Successively, \(x,y\in C^\alpha_\omega\), then \(f\in C^\eta_\omega\), and finally \(x\in C^{\alpha+\eta}_\omega\); the same holds for \(y\), and for the logarithms because \(x,y>0\).
\end{proof}

\begin{lemma}[{convexity; \cite{Ali10,VZ08,KSVZ16}}]\label{lem:4}

Let \(\varphi\in C^2\) be convex. For the Caputo derivative, let \(v\) be continuous on \([0,\omega]\) and such that the Marchaud forms of \(v\) and of \(\varphi(v)\) converge at every \(t\in(0,\omega]\) and represent \(D^\alpha v\) and \(D^\alpha\varphi(v)\); for the Weyl derivative, let \(v,\varphi(v)\in C^\theta_\omega\) with \(\theta>\alpha\). Then \(D^\alpha\varphi(v)\le\varphi'(v)\,D^\alpha v\) on \((0,\omega]\), respectively \(D^\alpha_W\varphi(v)\le\varphi'(v)D^\alpha_Wv\).
\end{lemma}

\begin{proof}

Fix \(t\) and set \[\chi(s)=\varphi(v(s))-\varphi(v(t))-\varphi'(v(t))(v(s)-v(t))\ge0.\] Then \(\chi(s)=O(|v(s)-v(t)|^2)\). We subtract the Marchaud forms of \(\varphi'(v(t))D^\alpha v(t)\) and \(D^\alpha\varphi(v)(t)\) term by term. No integration by parts is needed:
\[ \varphi'(v(t))D^\alpha v(t)-D^\alpha\varphi(v)(t)=\frac{1}{\Gamma(1-\alpha)}\Big[t^{-\alpha}\chi(0)+\alpha\int_0^t\frac{\chi(s)}{(t-s)^{1+\alpha}}\,ds\Big]\ge0. \]
For the Weyl derivative, the same subtraction gives \[\varphi'(v(t))D^\alpha_W v(t)-D^\alpha_W\varphi(v)(t)=\frac{\alpha}{\Gamma(1-\alpha)}\int_0^\infty\chi(t-\tau)\tau^{-1-\alpha}d\tau\ge0.\] The inequality is known for general convex \(\varphi\) and general nonincreasing kernels \cite{VZ08,KSVZ16}; for \(\varphi(v)=v^2/2\) it is Alikhanov’s inequality \cite{Ali10}.
\end{proof}

We apply Lemma~\ref{lem:4} with \(\varphi=\exp\) to \(u=\ln x\) and \(v=\ln y\) (the hypotheses hold by Lemma~\ref{lem:3}). Since \(D^\alpha x=D^\alpha e^u\le e^uD^\alpha u\), every solution satisfies
\begin{equation}\label{eq:41} D^\alpha\ln x\ \ge\ \varepsilon_1-\gamma_1y\ \ge\ -\bar\gamma_1\max y,\qquad D^\alpha\ln y\ \ge\ -\varepsilon_2+\gamma_2x\ \ge\ -\bar\varepsilon_2.
\end{equation}
The same holds for \(D^\alpha_W\).

\begin{lemma}[{integral relations}]\label{lem:5}

Let \(\varepsilon_i,\gamma_i\ge0\) be Hölder continuous and \(\alpha\in(0,1]\). For every solution of model C (with \(w(s)=(\omega-s)^{\alpha-1}\)) and of model W (with \(w\equiv1\)):

\begin{enumerate}[label=(\alph*)]

\item \[\int_0^\omega w(\varepsilon_1-\gamma_1y)x\,dt=0,\qquad \int_0^\omega w(-\varepsilon_2+\gamma_2x)y\,dt=0;\]

\item \[\int_0^\omega w\gamma_1y\,dt\ge\int_0^\omega w\varepsilon_1\,dt,\qquad \int_0^\omega w\gamma_2x\,dt\le\int_0^\omega w\varepsilon_2\,dt.\]
\end{enumerate}
\end{lemma}

\begin{proof}

In model C, for each of the functions \(x,y,\ln x,\ln y\), periodicity and Lemma~\ref{lem:3}(a) give \[0=v(\omega)-v(0)=I^\alpha[D^\alpha v](\omega)=\frac1{\Gamma(\alpha)}\int_0^\omega w\,D^\alpha v\,dt.\] Applied to \(x\) and \(y\), this gives (a); applied to \(\ln x\) and \(\ln y\) together with \eqref{eq:41}, it gives (b). In model W we use \(\langle D^\alpha_W v\rangle=0\).
\end{proof}

In the classical case both inequalities in (b) are equalities. In the fractional case only inequalities remain, but in the direction needed below. Lemma~\ref{lem:5} does not use the strict positivity of \(\gamma_i\).

\section{Harnack estimates}

In this section \(c\) is a Hölder continuous \(\omega\)-periodic function and \(z>0\) is a periodic solution (in the sense of model C or of model W) of \(D^\alpha z=c(t)z\). The proof of Lemma~\ref{lem:3}, with \(F=cz\), shows that \(z\) and \(\ln z\) have the properties stated there. We fix \(q\in(1,1/(1-\alpha))\) and \(q'\) with \(1/q+1/q'=1\); the constants below depend on this choice.

\begin{lemma}[{upper estimate}]\label{lem:6}

If \(c\le A\) for a constant \(A\ge0\), then \(\max z\le K\langle z\rangle\), where \(K\) depends only on \(\alpha,\omega,A\) and \(q\), and increases with \(A\).
\end{lemma}

\begin{proof}

\emph{Model C.} We write the equation as \(D^\alpha z+z=(c+1)z\). By Lemma~\ref{lem:1} with \(\mu=1\), since \(G_1>0\) and \(z>0\),
\[ \begin{aligned} z(t)&\le(A+1)\int_0^\omega G_1(t,s)z(s)\,ds\le(A+1)S_q\|z\|_{q'}\\ &\le(A+1)S_q(\max z)^{1-1/q'}(\omega\langle z\rangle)^{1/q'}, \end{aligned} \]
whence \[\max z\le\big((A+1)S_q\big)^{q'}\,\omega\,\langle z\rangle.\]

\emph{Model W.} We have \(z-\langle z\rangle=G_0*(cz)\) and \(\int_0^\omega c^-z\,dt=\int_0^\omega c^+z\,dt\) (the mean of \(D^\alpha_Wz\) is zero). Then
\[ \begin{aligned} z-\langle z\rangle&\le\int_0^\omega G_0^+(t-s)A\,z(s)\,ds+|\min G_0|\int_0^\omega c^-z\,dt\\ &\le A\|G_0^+\|_q(\max z)^{1-1/q'}(\omega\langle z\rangle)^{1/q'}+|\min G_0|\,A\,\omega\langle z\rangle. \end{aligned} \]
Let \(m=\max z\). By Young’s inequality, \[A\|G_0^+\|_q\,m^{1-1/q'}(\omega\langle z\rangle)^{1/q'}\le m/2+C_{q'}\big(A\|G_0^+\|_q\big)^{q'}\omega\langle z\rangle,\] where \(C_{q'}\) depends only on \(q'\). Hence \[K=2\big(1+|\min G_0|\,A\,\omega+C_{q'}(A\|G_0^+\|_q)^{q'}\omega\big). \qedhere \]
\end{proof}

\begin{lemma}[{lower estimate}]\label{lem:7}

If, in addition, \(D^\alpha\ln z\ge-M\) for a constant \(M\ge0\) and \(\max z\le K\langle z\rangle\), then \(\min z\ge\kappa\langle z\rangle\), where \[\kappa=\tfrac12e^{-B(1+2K/\alpha)},\qquad B=M\omega^\alpha/\Gamma(\alpha+1)\] in model C, and \(\kappa=\tfrac12e^{-B(1+2K)}\), \(B=|\min G_0|M\omega\) in model W.
\end{lemma}

\begin{proof}

Let \(v=\ln z\) and \(h=D^\alpha v+M\ge0\).

\emph{Model C.} We have \[v(t)-v(0)=I^\alpha h(t)-Mt^\alpha/\Gamma(\alpha+1),\] and periodicity gives \(I^\alpha h(\omega)=B\). Hence \(v\ge v(0)-B\), and \[\int_0^\omega(v-v(0))^+\,dt\le\int_0^\omega I^\alpha h\,dt=I^{\alpha+1}h(\omega)\le\frac\omega\alpha I^\alpha h(\omega)=\omega B/\alpha,\] since \[(\omega-s)^\alpha\le\omega(\omega-s)^{\alpha-1}.\]

The set \(\mathcal Z=\{z\ge\langle z\rangle/2\}\) has measure \(|\mathcal Z|\ge\omega/(2K)\), because \[\omega\langle z\rangle\le|\mathcal Z|K\langle z\rangle+\omega\langle z\rangle/2.\] On \(\mathcal Z\) we have \(v-v(0)\ge\ln(\langle z\rangle/2)-v(0)\). If the right-hand side is \(\le0\) the claim is immediate; otherwise integrating over \(\mathcal Z\) gives \(\ln(\langle z\rangle/2)-v(0)\le 2KB/\alpha\). Then \[\min z\ge z(0)e^{-B}\ge\kappa\langle z\rangle.\]

\emph{Model W.} Here \(D^\alpha_Wv=h-M\), \(\langle h\rangle=M\) and \(\int_0^\omega G_0\,dt=0\), so \[v-\langle v\rangle=G_0*h\ge(\min G_0)\int_0^\omega h\,dt=-B,\] and \[\int_0^\omega(v-\langle v\rangle)^+\,dt=\int_0^\omega(v-\langle v\rangle)^-\,dt\le\omega B.\] The rest of the argument is the same.
\end{proof}

By Lemma~\ref{lem:4} with \(\varphi=\exp\), \(D^\alpha\ln z\ge D^\alpha z/z=c\), so the hypothesis of Lemma~\ref{lem:7} holds with \(M=\max c^-\) (Lemma~\ref{lem:7} is stated with a general \(M\) because this is the form used in Proposition~\ref{prop:8}). Hence Lemmas~\ref{lem:6} and~\ref{lem:7} give the two-sided Harnack estimate: if \(|c|\le A\), then, for the fixed \(q\), \(\max z\le(K/\kappa)\min z\), where \(K\) and \(\kappa\) depend only on \(\alpha\), \(\omega\) and \(A\). Moreover, \(\kappa\) decreases as \(M\) or \(K\) increases.

\section{A priori bounds and proofs}

\begin{proposition}\label{prop:8}

 Assume (H\(^+\)) with Hölder continuous coefficients. (i) For every \(\alpha_*\in(0,1]\) there are \(0<r<R\) such that every solution of model C of order \(\alpha\in[\alpha_*,1]\) satisfies \(r\le x(t),y(t)\le R\). (ii) For every fixed order \(\alpha\in(0,1]\) there are \(0<r<R\) such that every solution of model W satisfies \(r\le x(t),y(t)\le R\); the same holds, with the same \(r,R\), for the systems in which \(\varepsilon_i,\gamma_i\) are replaced by \(\lambda\varepsilon_i,\lambda\gamma_i\), \(\lambda\in(0,1]\). In both cases \(r,R\) depend only on \(\alpha_*\) (respectively \(\alpha\)), \(\omega\), upper bounds for \(\bar\varepsilon_i,\bar\gamma_i\) and positive lower bounds for \(\underline{\gamma_i}\) and \(\langle\varepsilon_i\rangle\); they do not depend on the Hölder exponent or the Hölder norms.
\end{proposition}

\begin{proof}

In model C the constants of Lemmas~\ref{lem:1}, \ref{lem:6} and~\ref{lem:7} are bounded uniformly for \(\alpha\in[\alpha_*,1]\): \(S_q\) by Lemma~\ref{lem:1}, for one fixed \(q\in(1,1/(1-\alpha_*))\), while the remaining quantities (\(\int_0^\omega w\varepsilon_i\,dt\), \(\int_0^\omega w\gamma_i\,dt\), \(\omega^\alpha/\Gamma(\alpha+1)\), \(1/\alpha\)) are explicit and continuous in \(\alpha\); moreover, since \(w\ge\omega^{\alpha-1}\), \[\omega^\alpha\langle\varepsilon_i\rangle\le\int_0^\omega w\varepsilon_i\,dt\le\bar\varepsilon_i\,\omega^\alpha/\alpha,\] and likewise for \(\gamma_i\). Here \(q\) is a fixed function of \(\alpha_*\), and \(\delta\) in Lemma~\ref{lem:1} is taken for \(\mu=1\). In model W the order is fixed, which is all that Theorem~\ref{thm:2} needs. Multiplying the coefficients by \(\lambda\) only decreases \(A\) and \(M\) and does not change the ratios below; since \(K\) increases with \(A\) and \(\kappa\) decreases with \(M\) and \(K\), the bounds hold uniformly in \(\lambda\in(0,1]\). The positivity of \(\underline{\gamma_i}\) is used only in Steps 2 and 5. The proof proceeds in the following steps.

\begin{enumerate}[label=\arabic*.]

\item \textbf{Upper estimate for \(x\).} With \[c=\varepsilon_1-\gamma_1y\le\bar\varepsilon_1,\] Lemma~\ref{lem:6} gives \(\max x\le K_x\langle x\rangle\).

\item \textbf{Mean of \(x\).} By Lemma~\ref{lem:5}(b), and since \(w\ge\omega^{\alpha-1}\), we have \[\underline{\gamma_2}\,\omega^{\alpha-1}\!\int_0^\omega x\,dt\le\int_0^\omega w\varepsilon_2\,dt.\] So \[\langle x\rangle\le\xi:=\int_0^\omega w\varepsilon_2\,dt/(\underline{\gamma_2}\,\omega^\alpha)\] in model C and \[\langle x\rangle\le\xi:=\langle\varepsilon_2\rangle/\underline{\gamma_2}\] in model W, and \(\max x\le X_1:=K_x\xi\).

\item \textbf{Upper estimate for \(y\).} With \(c=-\varepsilon_2+\gamma_2x\le\bar\gamma_2X_1\), Lemma~\ref{lem:6} gives \(\max y\le K_y\langle y\rangle\).

\item \textbf{Lower estimate for \(y\).} By \eqref{eq:41} \(D^\alpha\ln y\ge-\bar\varepsilon_2\), and Lemma~\ref{lem:7} gives \(\min y\ge\kappa_y\langle y\rangle\).

\item \textbf{Bounds for \(\langle y\rangle\).} Lemma~\ref{lem:5}(a) gives \[\underline{\gamma_1}\min y\int_0^\omega wx\,dt\le\int_0^\omega w\gamma_1xy\,dt=\int_0^\omega w\varepsilon_1x\,dt\le\bar\varepsilon_1\int_0^\omega wx\,dt,\] i.e. \[\min y\le\bar\varepsilon_1/\underline{\gamma_1}.\] Hence \[\max y\le Y_1:=K_y\bar\varepsilon_1/(\underline{\gamma_1}\kappa_y).\] Lemma~\ref{lem:5}(b) gives \[\max y\ge\int_0^\omega w\varepsilon_1\,dt/\int_0^\omega w\gamma_1\,dt>0.\]

\item \textbf{Lower estimate for \(x\).} By \eqref{eq:41} \(D^\alpha\ln x\ge-\bar\gamma_1Y_1\), and Lemma~\ref{lem:7} gives \(\min x\ge\kappa_x\langle x\rangle\).

\item \textbf{Positive lower bound for \(x\).} Lemma~\ref{lem:5}(a) gives \[\max x\,\max y\int_0^\omega w\gamma_2\,dt\ge\int_0^\omega w\gamma_2xy\,dt=\int_0^\omega w\varepsilon_2y\,dt\ge\min y\int_0^\omega w\varepsilon_2\,dt.\] Hence \[\max x\ge(\kappa_y/K_y)\int_0^\omega w\varepsilon_2\,dt/\int_0^\omega w\gamma_2\,dt\] and \(\min x\ge\kappa_x\max x/K_x>0\). \end{enumerate}

Steps 4 and 5 give \[\min y\ge\frac{\kappa_y}{K_y}\max y\ge\frac{\kappa_y}{K_y}\,\frac{\int_0^\omega w\varepsilon_1\,dt}{\int_0^\omega w\gamma_1\,dt}. \qedhere \]
\end{proof}

\textbf{Proof of Theorems~\ref{thm:1} and~\ref{thm:3}.} Let \(P_\beta(x_0,y_0)\) be the value at time \(\omega\) of the solution of the Cauchy problem of order \(\beta\) in model C, and set \(\Phi_\beta(p)=\ln P_\beta(e^p)-p\), \(p\in\mathbb R^2\). The zeros of \(\Phi_\beta\) are exactly the solutions of model C of order \(\beta\).

\emph{Positivity and global existence.} Let \(U\subset\mathbb R^2\) be a bounded open box, to be chosen below, fix \(\alpha_*\in(0,1]\), and let \(\beta\in[\alpha_*,1]\), \(p\in\overline U\), \((x_0,y_0)=e^p\). Write \[f(t,z)=((\varepsilon_1-\gamma_1y)x,(-\varepsilon_2+\gamma_2x)y),\qquad z=(x,y).\] For \(k\) so large that \(e^p\in(1/k,k)^2\) for all \(p\in\overline U\), let \(f_k\) be bounded, globally Lipschitz in \(z\) and equal to \(f\) for \(z\in[1/k,k]^2\). The Cauchy problem with \(f_k\) has a unique solution \(z_k\) on \([0,\omega]\) \cite{Die10}. Let \([0,T_k]\) be the largest interval on which \(z_k\in[1/k,k]^2\); there \(z_k=(x,y)\) solves the original system. On this interval \(x\le x_0+\bar\varepsilon_1I^\beta x\), and the generalized Gronwall inequality \cite[Corollary 2]{YGD07} gives \[x\le x_0E_\beta(\bar\varepsilon_1t^\beta)\le\hat X:=x_0E_\beta(\bar\varepsilon_1\omega^\beta).\] Then \(y\le y_0+\bar\gamma_2\hat X\,I^\beta y\), and in the same way \[y\le\hat Y:=y_0E_\beta(\bar\gamma_2\hat X\omega^\beta).\] For the lower bounds, write the second equation as \(D^\beta y+my=(m-\varepsilon_2+\gamma_2x)y\) with \(m=\bar\varepsilon_2\). The right-hand side is nonnegative, and the resolvent formula (see the proof of Lemma~\ref{lem:1}) with the positive kernel \(t^{\beta-1}E_{\beta,\beta}(-mt^\beta)\) gives \(y\ge y_0E_\beta(-\bar\varepsilon_2t^\beta)\). In the same way, with \(m=\bar\gamma_1\hat Y\), \(x\ge x_0E_\beta(-\bar\gamma_1\hat Y t^\beta)\). The four bounds do not depend on \(k\) and are continuous in \((\beta,p)\), so they define a compact set \(\mathcal S\subset(0,\infty)^2\), depending only on \(\overline U\), \(\alpha_*\) and the coefficients, which contains \(z_k(t)\) for \(t\le T_k\). If \(k\) is so large that \(\mathcal S\subset(1/k,k)^2\), then \(T_k=\omega\), and \(z_k\) is a positive solution of the original problem on \([0,\omega]\). Any positive solution satisfies the same bounds, hence solves the problem with \(f_k\) and coincides with \(z_k\). On a box containing \(\mathcal S\) the function \(f\) is bounded by \(M_f\) and Lipschitz in \(z\) with constant \(\Lambda\).

\emph{Continuity in \((\beta,p)\).} For two solutions \(z=z_\beta(\cdot;p)\) and \(\tilde z=z_{\tilde\beta}(\cdot;\tilde p)\) with initial values \(z_0,\tilde z_0\), the difference \(\Delta=z-\tilde z\) satisfies
\[ |\Delta(t)|\le a+\frac{\Lambda}{\Gamma(\beta)}\int_0^t(t-s)^{\beta-1}|\Delta(s)|\,ds, \]
where
\[ a=|z_0-\tilde z_0|+M_f\int_0^\omega\Big|\tfrac{\tau^{\beta-1}}{\Gamma(\beta)}-\tfrac{\tau^{\tilde\beta-1}}{\Gamma(\tilde\beta)}\Big|d\tau. \]
The last integral tends to 0 as \(\tilde\beta\to\beta\) by dominated convergence, since \(\tau^{\beta-1}/\Gamma(\beta)\le\max(1,\omega)\,\tau^{\alpha_*-1}\) for \(\beta\in[\alpha_*,1]\). The generalized Gronwall inequality \cite[Corollary 2]{YGD07}, \cite[p. 188]{Hen81} (with \(g\equiv\Lambda/\Gamma(\beta)\) and constant \(a\)) gives \(|\Delta|\le aE_\beta(\Lambda\omega^\beta)\). Hence \((\beta,p)\mapsto\Phi_\beta(p)\) is continuous on \([\alpha_*,1]\times\overline U\); the same argument for the Riemann–Liouville problem is \cite[Theorem 2]{YGD07}, see also \cite{Die10}.

\emph{The case \(\beta=1\).} In the variables \((u_1,u_2)=(\ln x,\ln y)\) consider the classical systems \(u'=\lambda f_u(t,u)\), \[f_u=(\varepsilon_1-\gamma_1e^{u_2},\,-\varepsilon_2+\gamma_2e^{u_1}),\] \(\lambda\in(0,1]\); their solutions exist on \([0,\omega]\) by the previous step with \(\beta=1\) and the coefficients multiplied by \(\lambda\). Let \[\mathcal E_i=\int_0^\omega\varepsilon_i\,dt,\qquad \mathcal G_i=\int_0^\omega\gamma_i\,dt,\qquad p^*=(\ln(\mathcal E_2/\mathcal G_2),\ln(\mathcal E_1/\mathcal G_1)).\] The a priori bounds proved in the Appendix (with \((u_1,u_2)\) in place of \((u,v)\)) give \(|u_1-p^*_1|\le2\mathcal E_1\) and \(|u_2-p^*_2|\le2\mathcal E_2\) for every periodic solution. Let \(U_0\) be the open box of half-widths \(2\mathcal E_1+1\), \(2\mathcal E_2+1\) around \(p^*\), and let \(U\supset\overline{U_0}\). The map \[\mathcal H(\lambda,p)=\frac1\lambda\big(u_\lambda(\omega;p)-p\big)=\int_0^\omega f_u(t,u_\lambda(t;p))\,dt,\] extended by
\[ \mathcal H(0,p)=\mathcal F(p)=\big(\mathcal E_1-e^{p_2}\mathcal G_1,\ -\mathcal E_2+e^{p_1}\mathcal G_2\big), \]
is continuous on \([0,1]\times\overline U\) and has no zeros on \(\partial U\). Since \(\mathcal H(1,\cdot)=\Phi_1\) and the only zero of \(\mathcal F\) is \(p^*\), where \[\det D\mathcal F=e^{p^*_1+p^*_2}\mathcal G_1\mathcal G_2>0,\] we obtain \(\deg(\Phi_1,U,0)=1\). This is the averaging principle of Capietto–Mawhin–Zanolin \cite{CMZ92}.

\emph{Theorem~\ref{thm:3}.} Take any box \(U\supset\overline{U_0}\) and any \(\alpha_*\in(0,1)\). Then \(\Phi_\alpha\to\Phi_1\) uniformly on \(\overline U\) as \(\alpha\to1\), and \(\Phi_1\ne0\) on \(\partial U\). Hence \(\deg(\Phi_\alpha,U,0)=1\) for \(\alpha\) close to 1. This argument uses neither the Hölder assumption nor Sections 4 and 5.

\emph{Theorem~\ref{thm:1}.} Assume first that the coefficients are Hölder continuous. We choose the box \(U\) so that \(\overline{U_0}\cup[\ln r,\ln R]^2\subset U\), with \(r,R\) from Proposition~\ref{prop:8} for \(\alpha_*=\alpha\). Then no \(\Phi_\beta\), \(\beta\in[\alpha,1]\), vanishes on \(\partial U\), and the homotopy in \(\beta\) gives \(\deg(\Phi_\alpha,U,0)=\deg(\Phi_1,U,0)=1\). The general case is treated at the end of this section. \qed

\textbf{Proof of Theorem~\ref{thm:2}.} Assume first that the coefficients are Hölder continuous. We use Mawhin’s coincidence degree \cite{GM77} in the form of the reduction lemma \cite[Lemma B.2.1]{Fel18}: if \(L\) is Fredholm of index 0, \(N\) is \(L\)-completely continuous, \(Lu\ne\lambda Nu\) on \(\partial\Omega\cap\operatorname{dom}L\) for \(\lambda\in(0,1]\) and \(QN\ne0\) on \(\partial\Omega\cap\ker L\), then \[D_L(L-N,\Omega)=\deg_B(-JQN|_{\ker L},\Omega\cap\ker L,0),\] and a nonzero degree gives a solution in \(\Omega\) \cite[\S B.1]{Fel18}. We work in \(X=Z=C_\omega\times C_\omega\). The operator \(L\) acts componentwise:
\[ \operatorname{dom}L=\{x\in C_\omega:\ x-\langle x\rangle=G_0*f\ \text{for some}\ f\in C_\omega,\ \langle f\rangle=0\},\qquad Lx=f, \]
that is, \(L=D^\alpha_W\) in the Fourier sense (\(f\) is unique, because the Fourier coefficients of \(G_0\) do not vanish). Then \(\ker L=\mathbb R^2\), and \(\operatorname{Im}L=\{\langle f\rangle=0\}\) (because \(G_0*f\in C_\omega\) for \(f\in C_\omega\), as \(G_0\in L^1\)) is closed and of codimension 2, so \(L\) is Fredholm of index 0. We take \(P=Q=\langle\cdot\rangle\) and \(J=\mathrm{id}\). The inverse \(K_P=G_0*\) of \(L\) on the functions of mean zero is compact, because \(G_0\in L^1\) is an \(L^1\)-limit of continuous kernels, and convolution with a continuous kernel is compact on \(C_\omega\) (Arzelà–Ascoli), and \(\|(G_0-G_n)*f\|_\infty\le\|G_0-G_n\|_{L^1}\|f\|_\infty\); since \(N\) is continuous and maps bounded sets to bounded sets, it is \(L\)-completely continuous \cite[\S B.1]{Fel18}. The nonlinearity \[N(x,y)=((\varepsilon_1-\gamma_1y)x,(-\varepsilon_2+\gamma_2x)y)\] acts on \(x,y\) themselves, not on their logarithms, so \(Lz=\lambda Nz\) is exactly the \(\lambda\)-scaled system of Proposition~\ref{prop:8}. Let \[x^*=\langle\varepsilon_2\rangle/\langle\gamma_2\rangle,\qquad y^*=\langle\varepsilon_1\rangle/\langle\gamma_1\rangle,\] and \(\Omega=\{(x,y)\in X:\ r'<x,y<R'\}\) with \(0<r'<\min(r,x^*,y^*)\) and \(R'>\max(R,x^*,y^*)\); \(\Omega\) is open and bounded in \(X\). A solution of \(Lz=\lambda Nz\) in \(\overline\Omega\) is positive, regular by Lemma~\ref{lem:3}(b), and therefore lies strictly inside \(\Omega\) by Proposition~\ref{prop:8} (with \(\alpha_*=\alpha\)). The set \(\partial\Omega\cap\ker L\) is the boundary of the square \([r',R']^2\), which lies in the open positive quadrant. In the positive quadrant \(QN\) vanishes on \(\ker L\) only at \((x^*,y^*)\in\Omega\), where the Jacobian \[\begin{pmatrix}0&-\langle\gamma_1\rangle x^*\\ \langle\gamma_2\rangle y^*&0\end{pmatrix}\] has determinant \[\langle\gamma_1\rangle\langle\gamma_2\rangle x^*y^*>0.\] Since \(\dim\ker L=2\), \(\deg_B(-JQN)=\deg_B(JQN)=1\). \qed

\emph{Continuous coefficients.} It remains to remove the Hölder assumption in Theorems~\ref{thm:1} and~\ref{thm:2}. Let \(\varepsilon_i,\gamma_i\) be continuous and satisfy (H\(^+\)). Mollification with a nonnegative kernel gives smooth \(\omega\)-periodic functions \(\varepsilon_i^n,\gamma_i^n\) that converge uniformly to \(\varepsilon_i,\gamma_i\), have the same means, and satisfy \(\max\varepsilon_i^n\le\bar\varepsilon_i\), \(\max\gamma_i^n\le\bar\gamma_i\), \(\min\gamma_i^n\ge\underline{\gamma_i}\). By the case of Hölder continuous coefficients, the corresponding systems have solutions \((x_n,y_n)\), and by Proposition~\ref{prop:8} \(r\le x_n,y_n\le R\) with \(r,R\) independent of \(n\). In model C, \(x_n=x_n(0)+I^\alpha F_n\) with \(F_n\) uniformly bounded, so \((x_n)\) is bounded in \(C^\alpha[0,\omega]\), and likewise \((y_n)\). A subsequence converges uniformly to a positive pair \((x,y)\), which satisfies the integral equations of model C and \(x(\omega)=x(0)\), \(y(\omega)=y(0)\). In model W, \(x_n-\langle x_n\rangle=G_0*f_n\) with \(f_n\) bounded in \(C_\omega\), and \(G_0*\) is compact. A subsequence of \((x_n,y_n)\) converges uniformly to a positive pair \((x,y)\); then \(f_n\to f=(\varepsilon_1-\gamma_1y)x\) uniformly, \(\langle f\rangle=0\) and \(x-\langle x\rangle=G_0*f\), that is, \(D^\alpha_Wx=f\) in the Fourier sense of Section 2; similarly for \(y\). In model C the limit is a solution in the sense of Section 2, because \(x-x(0)=I^\alpha F\) with continuous \(F\).

\section{Numerical results}

Solutions of model C were computed with the Diethelm–Ford–Freed predictor–corrector scheme \cite{DFF02} (1500 steps per period) and shooting, with the shooting equations solved to the tolerance \(10^{-12}\). Solutions of model W were computed by Fourier collocation (256 nodes); the residual is at most \(3\cdot10^{-12}\). We use two examples.

\emph{Example 1}. The period is \(\omega=2\pi\), and \(\varepsilon_1=(2+\sin t)/10\), \(\varepsilon_2=(3+\cos t)/10\), \(\gamma_1=\gamma_2=1\). It satisfies (H\(^+\)).

\emph{Example 2} (\cite{T96}). The period is \(\omega=\pi\), and \(\varepsilon_1=\sin^2t\), \(\gamma_1=\cos^22t\), \(\varepsilon_2=\cos^2t\), \(\gamma_2=\sin^23t\). Here the functions \(\gamma_i\) have zeros, so Theorems~\ref{thm:1} and~\ref{thm:2} do not apply.

\begin{figure}[!htb]
\centering
\includegraphics{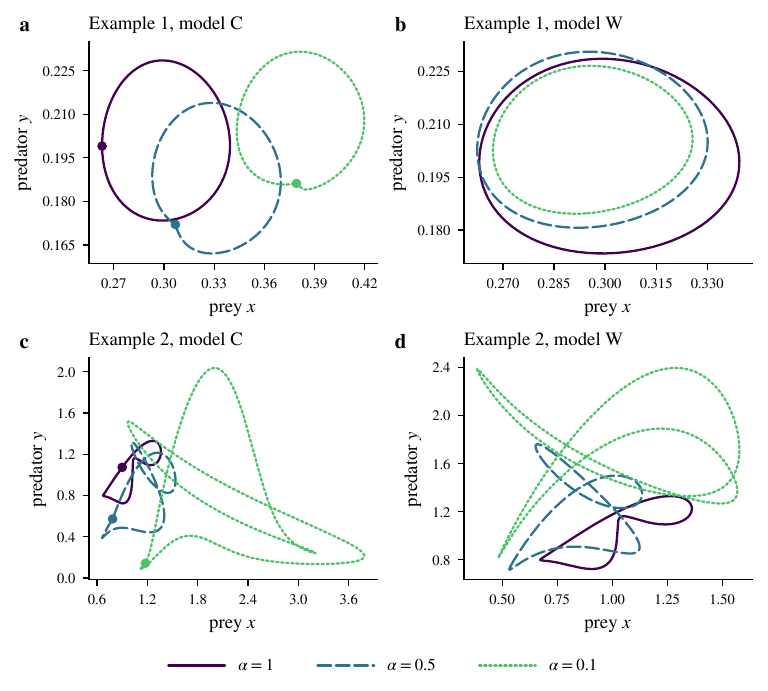}
\caption{Phase portraits of the periodic solutions.}\label{fig:phase}
\end{figure}

Figure~\ref{fig:phase} shows, in the plane \((x,y)\), one period of the positive periodic solutions: Example 1 at the top, Example 2 at the bottom, model C on the left and model W on the right, for \(\alpha=1,\ 0.5,\ 0.1\). Each value of \(\alpha\) has its own line style, so the curves can be distinguished without color. At \(\alpha=1\) the two models coincide. In model C the dot marks the point \(t=0=\omega\); for \(\alpha<1\) the curve has a corner there, because after each reset of the memory the derivative of the solution behaves like \(t^{\alpha-1}\). In Example 2, where the functions \(\gamma_i\) have zeros, the oscillation grows as \(\alpha\) decreases.

\begin{table}[htbp]
\centering
\renewcommand{\arraystretch}{1.25}\setlength{\tabcolsep}{8pt}
\caption{Model C.}\label{tab:modelC}
\begin{tabular}{|c|r|r|r|r|r|}
\hline
Example & $\alpha$ & $\max x/\min x$ & $\max y/\min y$ & $\rho_1$ & $\rho_2$ \\ \hline
\multirow{4}{*}{1} & 1 & 1.291 & 1.318 & 1 & 1 \\ \cline{2-6}
 & 0.95 & 1.286 & 1.322 & 1.003 & 0.998 \\ \cline{2-6}
 & 0.75 & 1.274 & 1.329 & 1.015 & 0.991 \\ \cline{2-6}
 & 0.55 & 1.265 & 1.324 & 1.021 & 0.985 \\ \hline
\multirow{4}{*}{2} & 1 & 2.028 & 1.838 & 1 & 1 \\ \cline{2-6}
 & 0.95 & 2.081 & 1.897 & 1.012 & 0.988 \\ \cline{2-6}
 & 0.75 & 2.244 & 2.175 & 1.077 & 0.924 \\ \cline{2-6}
 & 0.55 & 2.316 & 2.993 & 1.176 & 0.817 \\ \hline
\end{tabular}
\end{table}

Table~\ref{tab:modelC} lists, for model C, the ratios \(\max/\min\) and the quantities \[\rho_1=\frac{\int_0^\omega w\gamma_1y\,dt}{\int_0^\omega w\varepsilon_1\,dt},\qquad \rho_2=\frac{\int_0^\omega w\gamma_2x\,dt}{\int_0^\omega w\varepsilon_2\,dt},\] computed with the weight integrated exactly (product integration). The inequalities of Lemma~\ref{lem:5}(b) mean \(\rho_1\ge1\ge\rho_2\). They hold in every row and are equalities at \(\alpha=1\). The maxima and minima are taken over the grid values, including \(t=0\).

In model W, solutions were found for \(\alpha=1\), 0.9, 0.8, 0.7, 0.6, 0.5, 0.4, 0.3, 0.2 and 0.1, with the same 256 nodes. For Example 1: \(x\in[0.262,\,0.330]\), \(y\in[0.181,\,0.231]\) at \(\alpha=0.5\), and \(x\in[0.267,\,0.326]\), \(y\in[0.185,\,0.227]\) at \(\alpha=0.1\). For Example 2: \(x\in[0.532,\,1.136]\), \(y\in[0.718,\,1.761]\) at \(\alpha=0.5\), and \(x\in[0.386,\,1.578]\), \(y\in[0.822,\,2.396]\) at \(\alpha=0.1\).

In model C, solutions were also found for \(\alpha\in\{0.4,\,0.3,\,0.2,\,0.1\}\). At \(\alpha=0.1\), Example 1 has \(x(0)=0.37912\), \(y(0)=0.18617\) (3000 steps; 0.37915 and 0.18617 with 1500 steps), and Example 2 has \(x\in[0.967,\,3.781]\), \(y\in[0.081,\,2.025]\).

The formulas of Lemmas~\ref{lem:1} and~\ref{lem:2} were also checked for \(\alpha\in\{0.55,\,0.75,\,0.95\}\), \(\omega=2\pi\), \(\mu=1\): \(G_\mu>0\), \(\int_0^\omega G_\mu\,ds=1\) to quadrature accuracy, \(\sup_t\|G_\mu(t,\cdot)\|_{L^2}\approx2.46,\ 0.94,\ 0.73\) (maximum over 400 points of a geometric grid in \(t\), attained for small \(t\)), the formula with \(\zeta(1-\alpha,t/\omega)\) agrees with the Fourier series, summed in closed form through the polylogarithm, to \(10^{-30}\) in 30-digit arithmetic, and \(\min G_0=-0.347,\ -0.419,\ -0.485\).

\section{Remarks}

A natural question is whether Theorems~\ref{thm:1} and~\ref{thm:2} hold without the condition \(\underline{\gamma_1},\underline{\gamma_2}>0\). For model C, Theorem~\ref{thm:3} gives a positive answer near \(\alpha=1\); for model W the question is open even there, because no finite-dimensional shooting map is available and the coincidence degree argument needs a priori bounds along the whole homotopy. The computations for the example of \cite{T96} support a positive answer in both models for all \(\alpha\) down to 0.1. Uniqueness and stability of the periodic solution are not addressed here.

Lemma~\ref{lem:4} is known for arbitrary convex \(\varphi\) and general kernels \cite{VZ08,KSVZ16}. Weak Harnack inequalities for time-fractional evolution equations obtained through the logarithmic transformation go back to \cite{Zac13}; Lemmas~\ref{lem:6} and~\ref{lem:7} are a simpler periodic version for ordinary equations.

\section*{Appendix. An alternative proof in the classical case}
\setcounter{theorem}{0}\renewcommand{\thetheorem}{A.\arabic{theorem}}

For completeness we give a short proof of the result of \cite{T96} by Mawhin’s continuation theorem. Its a priori bounds and degree computation are used in the proof of Theorems~\ref{thm:1} and~\ref{thm:3}.

\begin{theorem}[{\cite{T96}}]\label{thm:4}

Under (H) the classical system \(x'=(\varepsilon_1-\gamma_1y)x\), \(y'=(-\varepsilon_2+\gamma_2x)y\) has a positive \(\omega\)-periodic solution.
\end{theorem}

\begin{proof}

Write \[\mathcal E_i=\int_0^\omega\varepsilon_i\,dt>0,\qquad \mathcal G_i=\int_0^\omega\gamma_i\,dt>0.\] With \(u=\ln x\), \(v=\ln y\) the system becomes
\[ u'=\varepsilon_1(t)-\gamma_1(t)e^{v},\qquad v'=-\varepsilon_2(t)+\gamma_2(t)e^{u}, \]
and positive periodic solutions of the original system correspond to periodic solutions \((u,v)\). Take \(X=Z=C_\omega\times C_\omega\), \(L=d/dt\) with \[\operatorname{dom}L=C^1_\omega\times C^1_\omega,\] \[N(u,v)=(\varepsilon_1-\gamma_1e^{v},-\varepsilon_2+\gamma_2e^{u})\] and \(P=Q=\langle\cdot\rangle\). Then \(\ker L=\mathbb R^2\), \(\operatorname{Im}L=\{\langle f\rangle=0\}\), \(L\) is Fredholm of index 0, and \(N\) is \(L\)-completely continuous, because \(K_P\) (integration with mean zero) is compact on \(C_\omega\).

\emph{A priori bounds.} Let \((u,v)\) be a periodic solution of \[u'=\lambda(\varepsilon_1-\gamma_1e^{v}),\qquad v'=\lambda(-\varepsilon_2+\gamma_2e^{u})\] with \(\lambda\in(0,1]\). Integration over a period gives \[\int_0^\omega\gamma_1e^{v}\,dt=\mathcal E_1,\qquad \int_0^\omega\gamma_2e^{u}\,dt=\mathcal E_2.\] Hence
\[ \operatorname{osc}u\le\int_0^\omega|u'|\,dt\le\lambda\Big(\mathcal E_1+\int_0^\omega\gamma_1e^{v}\,dt\Big)\le2\mathcal E_1,\qquad \operatorname{osc}v\le2\mathcal E_2. \]
From \[\mathcal G_2e^{\min u}\le \mathcal E_2\le\mathcal G_2e^{\max u}\] we get \[\ln(\mathcal E_2/\mathcal G_2)\in[\min u,\max u],\] so \(|u-\ln(\mathcal E_2/\mathcal G_2)|\le2\mathcal E_1\), and likewise \(|v-\ln(\mathcal E_1/\mathcal G_1)|\le2\mathcal E_2\).

\emph{Degree.} Let \[p^*=(\ln(\mathcal E_2/\mathcal G_2),\ln(\mathcal E_1/\mathcal G_1))\] and let \(\Omega_1\) be the set of \((u,v)\in X\) with \(|u-p^*_1|<2\mathcal E_1+1\), \(|v-p^*_2|<2\mathcal E_2+1\). By the bounds, \(Lz\ne\lambda Nz\) on \(\partial\Omega_1\) for \(\lambda\in(0,1]\). On \(\ker L\), \[\omega\,QN(u,v)=(\mathcal E_1-\mathcal G_1e^{v},\,-\mathcal E_2+\mathcal G_2e^{u})\] vanishes only at \(p^*\in\Omega_1\), where its Jacobian \[\begin{pmatrix}0&-\mathcal G_1e^{p^*_2}\\ \mathcal G_2e^{p^*_1}&0\end{pmatrix}\] has positive determinant. By Mawhin’s reduction lemma \cite{GM77}, \cite[Lemma B.2.1]{Fel18}, the coincidence degree is \[\deg_B(-JQN,\Omega_1\cap\ker L,0)=\deg_B(JQN,\Omega_1\cap\ker L,0)=1\] (here \(\dim\ker L=2\) and \(J=\mathrm{id}\)), so \(Lz=Nz\) has a solution in \(\Omega_1\). Then \((x,y)=(e^u,e^v)\) is the required solution.
\end{proof}

The same bounds and the same degree, expressed in terms of the shooting map, are used in the case \(\beta=1\) of the proof of Theorems~\ref{thm:1} and~\ref{thm:3} (Section 6). The original proof in \cite{T96} is based instead on the index of fixed points in cones \cite{KZ84}.

\medskip

\noindent\textbf{Use of AI tools.} The author used the AI assistant Claude (Anthropic) for help with language editing, typesetting, numerical computations and checking of the arguments. The author takes full responsibility for the content of the paper.

\end{document}